\documentclass[11pt, reqno]{amsart}
\usepackage{amssymb,amsmath,epsfig,mathrsfs, enumerate, xparse, mathtools}
\usepackage[french, english]{babel}
\usepackage{lipsum}
\usepackage{tikz}
\usetikzlibrary{arrows.meta,patterns,positioning,calc}
\usepackage[pagewise]{lineno}
\usepackage[nodisplayskipstretch]{setspace}
\usepackage{graphicx}\usepackage[normalem]{ulem}
\usepackage{fancyhdr}
\usepackage[margin=2.5cm]{geometry}
\usepackage{hyperref}
\hypersetup{
	colorlinks   = true,
	urlcolor     = blue,
	linkcolor    = blue,
	citecolor   = red ,
	bookmarksopen=true
}

\theoremstyle{plain}
\newtheorem{thrm}{Theorem}[section]
\newtheorem{lemma}[thrm]{Lemma}
\newtheorem{prop}[thrm]{Proposition}

\allowdisplaybreaks
\begin{document}
	% begin top matter
	% ***************** macroes needed for this paper ************************
	\newcommand{\sn}{\mathbb{S}^{n-1}}
	\newcommand{\SL}{\mathcal L^{1,p}( D)}
	\newcommand{\Lp}{L^p( Dega)}
	\newcommand{\CO}{C^\infty_0( \Omega)}
	\newcommand{\Rn}{\mathbb R^n}
	\newcommand{\Rm}{\mathbb R^m}
	\newcommand{\R}{\mathbb R}
	\newcommand{\Om}{\Omega}
	\newcommand{\Hn}{\mathbb H^n}
	\newcommand{\A}{\alpha }
	\newcommand{\B}{\beta}
	\newcommand{\eps}{\ve}
	\newcommand{\BVX}{BV_X(\Omega)}
	\newcommand{\p}{\partial}
	\newcommand{\IO}{\int_\Omega}
	\newcommand{\bG}{\boldsymbol{G}}
	\newcommand{\bg}{\mathfrak g}
	\newcommand{\bz}{\mathfrak z}
	\newcommand{\bv}{\mathfrak v}
	\newcommand{\Bux}{\mbox{Box}}
	\newcommand{\e}{\ve}
	\newcommand{\X}{\mathcal X}
	\newcommand{\Y}{\mathcal Y}
	\newcommand{\Z}{\mathcal Z}
	\newcommand{\la}{\lambda}
	\newcommand{\vf}{\varphi}
	\newcommand{\rhh}{|\nabla_H \rho|}
	\newcommand{\Ba}{\mathcal{B}_\beta}
	\newcommand{\Za}{Z_\beta}
	\newcommand{\ra}{\rho_\beta}
	\newcommand{\n}{\nabla}
	\newcommand{\vt}{\vartheta}
	\newcommand{\its}{\int_{\{y=0\}}}
	\newcommand{\py}{\partial_y^a}

	\numberwithin{equation}{section}

	\newcommand{\RN} {\mathbb{R}^N}
	\newcommand{\Sob}{S^{1,p}(\Omega)}
	\newcommand{\Dxk}{\frac{\partial}{\partial x_k}}
	\newcommand{\Co}{C^\infty_0(\Omega)}
	\newcommand{\Je}{J_\ve}
	\newcommand{\beq}{\begin{equation}}
		\newcommand{\bea}[1]{\begin{array}{#1} }
			\newcommand{\eeq}{ \end{equation}}
		\newcommand{\ea}{ \end{array}}
	\newcommand{\eh}{\ve h}
	\newcommand{\Dxi}{\frac{\partial}{\partial x_{i}}}
	\newcommand{\Dyi}{\frac{\partial}{\partial y_{i}}}
	\newcommand{\Dt}{\frac{\partial}{\partial t}}
	\newcommand{\aBa}{(\alpha+1)B}
	\newcommand{\GF}{\psi^{1+\frac{1}{2\alpha}}}
	\newcommand{\GS}{\psi^{\frac12}}
	\newcommand{\HFF}{\frac{\psi}{\rho}}
	\newcommand{\HSS}{\frac{\psi}{\rho}}
	\newcommand{\HFS}{\rho\psi^{\frac12-\frac{1}{2\alpha}}}
	\newcommand{\HSF}{\frac{\psi^{\frac32+\frac{1}{2\alpha}}}{\rho}}
	\newcommand{\AF}{\rho}
	\newcommand{\AR}{\rho{\psi}^{\frac{1}{2}+\frac{1}{2\alpha}}}
	\newcommand{\PF}{\alpha\frac{\psi}{|x|}}
	\newcommand{\PS}{\alpha\frac{\psi}{\rho}}
	\newcommand{\ds}{\displaystyle}
	\newcommand{\Zt}{{\mathcal Z}^{t}}
	\newcommand{\XPSI}{2\alpha\psi \begin{pmatrix} \frac{x}{\left< x \right>^2}\\ 0 \end{pmatrix} - 2\alpha\frac{{\psi}^2}{\rho^2}\begin{pmatrix} x \\ (\alpha +1)|x|^{-\alpha}y \end{pmatrix}}
	\newcommand{\ZZ}{ \begin{pmatrix} xx^{t} & (\alpha + 1)|x|^{-\alpha}x y^{t}\\
			(\alpha + 1)|x|^{-\alpha}x^{t} y &   (\alpha + 1)^2  |x|^{-2\alpha}yy^{t}\end{pmatrix}}
	\newcommand{\norm}[1]{\lVert#1 \rVert}
	\newcommand{\ve}{\varepsilon}
	\newcommand{\D}{\operatorname{div}}
	\newcommand{\G}{\mathscr{G}}
	\newcommand{\w}{\tilde{w}}
	\newcommand{\s}{\sigma}

	\title[Landis type decay etc.]{ A space-like Landis theorem for parabolic equations with time-independent potentials}

	\author{Vedansh Arya}
\address{Department of Mathematics, Indian Institute of Technology Kanpur,  Kanpur,  India}\email[Vedansh Arya]{vedansh@iitk.ac.in}
	
\author{Agnid Banerjee}
\address{School of Mathematical and Statistical Sciences\\ Arizona State University \\ Tempe, AZ 85287-1804\\USA}\email[Agnid Banerjee]{agnid.banerjee@asu.edu}

\maketitle
\begin{abstract}
We establish a space-like Landis-type uniqueness result
for ancient solutions to parabolic equations with bounded,
time-independent, real-valued potentials satisfying a
suitable gradient decay assumption. Inspired by the work
of F.-H. Lin, we use time derivative estimates to construct
a global elliptic lifting of the parabolic solution.
The desired result is then obtained by adapting the
elliptic argument of Lin and Wang in combination with
a quantitative propagation-of-smallness estimate.
\end{abstract}

\section{Introduction and statement of main result}

In the late 1960s, Landis (see \cite{KLa}) conjectured
that if a solution in an exterior domain
$\Om=\Rn\setminus K$ to the equation
\begin{equation}\label{f0}
\Delta u=V(x)u
\end{equation}
decays faster than $e^{-\kappa|x|}$ for some
$\kappa>\|V\|_{L^\infty(\Om)}^{1/2}$, then
$u\equiv0$ in $\Om$. This conjecture can be viewed
as a unique continuation property at infinity for
the Schr\"odinger equation \eqref{f0}.

In the complex-valued setting, Landis' conjecture
was disproved by Meshkov, who constructed a bounded
complex-valued potential $V$ and a nontrivial
solution $u$ to \eqref{f0} satisfying
\[
|u(x)|\leq Ce^{-c|x|^{4/3}},
\]
see \cite{Me}. Subsequently, Bourgain and Kenig
showed in \cite{BK} that if $u$ is a bounded
solution to \eqref{f0} in $\Rn$, with
$\|V\|_{L^\infty}\leq1$ and $|u(0)|=1$, then
one has the quantitative lower bound
\begin{equation}\label{bk}
\int_{B_1(x_0)}|u(x)|^2\,dx
\geq c\exp\left(-C|x_0|^{4/3}\log|x_0|\right)
\end{equation}
for $|x_0|$ sufficiently large. Such a lower bound
played a crucial role in their resolution of the
Anderson localization problem for the Bernoulli
model. In view of Meshkov's example, the exponent
$4/3$ in \eqref{bk} is optimal in the complex-valued
setting, up to the logarithmic correction.

In the planar case, Landis' conjecture for
real-valued solutions and potentials has been
settled in the recent work \cite{LMNN}.
We also refer to the recent work \cite{FI} for
counterexamples involving real-valued potentials
in dimensions $n\geq3$, which shed further light
on the sharpness of the Bourgain--Kenig estimate
in higher dimensions.

For various other partial results on Landis' conjecture
and its variants, we refer to
\cite{D,DKW,DW, KSW, KW,LUW,LW,Ro}.
It is worth noting that a common feature of several
of these works is the use of a suitable translation
and rescaling of the equation, thereby reducing the
problem of quantitative uniqueness at infinity to
that of local quantitative unique continuation.

To the best of our knowledge, the framework of ancient
solutions for studying parabolic Landis-type questions
was first introduced in \cite{ABG}. The approach therein is based on a suitable rescaling
of the equation and makes use of the sharp space-like
quantitative unique continuation estimates established
in \cite{AB,ABG}. These estimates build upon the
foundational works of Escauriaza, Fern\'andez and
Vessella \cite{EF,EFV} on space-like strong unique
continuation and doubling properties for parabolic
equations.These estimates can be regarded as parabolic counterparts
of the celebrated elliptic results of Donnelly and
Fefferman and of the subsequent results of Bakri for
Schr\"odinger equations with differentiable potentials
(see \cite{DF1,DF2,Bk}).

In view of the sharp dependence of the vanishing order
on the norm of the potential in these works, it is
natural to ask whether an additional decay assumption
on the spatial derivatives of the potential can be
exploited to obtain improved Landis-type estimates,
as was accomplished in the elliptic setting by Lin
and Wang in \cite{LW}. However, a direct adaptation
of their elliptic bootstrapping argument to the
quantitative estimates in \cite{AB,ABG} encounters
certain technical obstructions. These arise, in
particular, in the monotonicity-in-time argument
that is used to transfer the quantitative information
furnished by the Carleman estimate to a fixed time
slice. The dependence of the resulting estimates on
the rescaling parameters does not readily lend itself
to the iteration needed to fully exploit the decay
of the derivatives of the potential.

In the present work, we circumvent these difficulties
in the case of time-independent, real-valued potentials.
More precisely, we establish the following space-like
Landis-type uniqueness result for ancient solutions.

\subsection*{Statement of the main result}
\begin{thrm}\label{main}
Let $V\in C^1(\mathbb R^n;\mathbb R)$ satisfy
\[
|V(x)|\le M \quad \text{in }\mathbb R^n,
\qquad
|\nabla V(x)|\le \frac{M}{|x|} \quad \text{for } |x|\ge 1.
\]
Let $u$ be a solution of
\[
u_t=\Delta u-Vu \qquad \text{in }\mathbb R^n\times(-\infty,0]
\]
satisfying
\begin{equation}\label{grw}
|u(x,t)|\le M_0\exp\!\bigl(b(|x|+\sqrt{|t|})\bigr)
\end{equation}
for some constants $M_0,b>0$. If $u\not\equiv 0$, then for every
$\eta>0$ there exist constants $C,R_0>0$ such that
\[
\inf_{|x_0|=R}\int_{B_1(x_0)} |u(x,0)|^2\,dx
\ge \exp\!\bigl(-CR^{1+\eta}\bigr)
\qquad \text{for all }R\ge R_0.
\]

In particular, if for some $\varepsilon>0$,
\[
\int_{\mathbb R^n} e^{|x|^{1+\varepsilon}} |u(x,0)|^2\,dx
<\infty,
\]
then $u\equiv 0$ in $\mathbb R^n\times(-\infty,0]$.
\end{thrm}

We briefly describe the main ingredients of the proof.
Inspired by the work of F.-H. Lin \cite{L}, we use quantitative
estimates on the time derivatives of ancient solutions
to construct a global elliptic lifting. A crucial
observation is that the gradient decay of the lifted
potential is governed by the distance from the origin
in the original spatial variables, rather than in
the augmented space. Consequently, the results in
\cite{LW} cannot be invoked directly, and a suitable
modification of their bootstrapping argument is needed.
This is accomplished by a careful choice of the
rescaling parameters in conjunction with a quantitative
three-ball inequality. Finally, a quantitative
propagation-of-smallness estimate enables us to
transfer the decay information from the original
parabolic solution to the lifted one.

The paper is organized as follows. In Section~\ref{s:el},
we construct the global elliptic lifting $W$ of $u$
and establish the requisite exponential growth bounds.
In Section~\ref{s:p}, we derive a quantitative
propagation-of-smallness estimate that enables us to
relate the decay properties of $W$ to those of $u$.
Section~\ref{s:4} is devoted to establishing the
quantitative three-ball inequality. In Section~\ref{s:5},
we use this inequality in a bootstrapping argument to
establish a quantitative lower bound at infinity for
the lifted solution $W$, and subsequently complete
the proof of Theorem~\ref{main}.

 \textbf{Declaration on the use of AI tools:} ChatGPT assisted with the presentation, with Figures, and with checking details of the exposition. 
All mathematical ideas, results, and arguments were developed exclusively by the authors.
\section{Global elliptic lifting}\label{s:el}
\begin{lemma}\label{lift}
Under the growth hypothesis of Theorem~\ref{main}, with time independent $V$, there is an even-in-$y$ solution $W$ on $\R^{n+1}$ satisfying
\begin{equation}\label{ell}
 \Delta_{x,y}W=V(x)W,\qquad W(x,0)=u(x,0),\qquad W_y(x,0)=0,
\end{equation}
and $|W(x,y)|\le C e^{C(|x|+|y|)}$.
\end{lemma}
\begin{proof}
The function $W$ is built via an appropriate power series expansion inspired by Tychonoff type construction for the heat equation. In order to do that, we require appropriate estimates on the time derivatives.  Such estimates are inspired by the method of Zhang in \cite{Zh}.   Fix $a>b$ ( with $b$ as in Theorem \ref{main}) and let $\eta(x)=e^{-2a\sqrt{1+|x|^2}}$. A direct computation shows  $|\nabla\eta|\le 2a\eta$ and furthermore we obtain  from the growth condition \eqref{grw} that 
\begin{equation}\label{growthX}
 \int_{\Rn}u(x,t)^2\eta(x)\,dx\le C e^{2b\sqrt{|t|}}.
\end{equation}
We first prove a weighted time-derivative estimate, with a constant independent of the length of the time interval.

\emph{Step 1: Weighted energy estimates.}

Let $w$ be a solution to
\[
w_t-\Delta w+V(x)w=0
\]
in $\mathbb R^n\times(-T,0)$, where $T>1$.
We first note that  by De Giorgi- Nash-Moser estimates followed by repeated difference quotients in time which uses the time independent nature of the potential in a crucial way, it follows that $w$ has time derivatives of every order. Let
\[
\eta(x)=e^{-2a\sqrt{1+|x|^2}}.
\]
We note that $|\nabla\eta|\leq C\eta$.
Throughout this step, all spatial integrals are
taken over $\Rn$.

Multiplying the equation by $w\eta$ and integrating
by parts, we obtain
\[
\frac{1}{2}\frac{d}{dt}\int w^2\eta\,dx
+\int |\nabla w|^2\eta\,dx
=
-\int w\langle\nabla w,\nabla\eta\rangle\,dx
-\int Vw^2\eta\,dx.
\]
By Young's inequality, we thus have
\begin{equation}\label{e1}
\frac{d}{dt}\int w^2\eta\,dx
+\int |\nabla w|^2\eta\,dx
\leq C\int w^2\eta\,dx.
\end{equation}
Integrating \eqref{e1} against a suitable
 cut-off function in $t$ which vanishes at $-T$
and equals one in $[-T+1/2,0]$, we obtain the following Caccioppoli type energy estimate
\begin{equation}\label{e2}
\int_{-T+1/2}^{0}\int |\nabla w|^2\eta\,dx\,dt
\leq C\int_{-T}^{0}\int w^2\eta\,dx\,dt.
\end{equation}

Next, multiplying the equation by $w_t\eta$ and
integrating by parts, we obtain

\begin{align}
\int w_t^2\eta\,dx
&+\frac{1}{2}\frac{d}{dt}
\int\left(|\nabla w|^2+Vw^2\right)\eta\,dx\\
&=-\int w_t\langle\nabla w,\nabla\eta\rangle\,dx,
\end{align}

where we have crucially used the time independence
of $V$.  Using $|\nabla \eta| \leq 2a \eta$, another application of Young's inequality
gives
\begin{equation}\label{e4}
\int w_t^2\eta\,dx
+\frac{d}{dt}
\int\left(|\nabla w|^2+Vw^2\right)\eta\,dx
\leq C\int|\nabla w|^2\eta\,dx.
\end{equation}

Let $M=||V||_{L^\infty}$ and set
\[
E(t)=\int\left(|\nabla w|^2+
(V+M+1)w^2\right)\eta\,dx.
\]
Since the $L^{\infty}$ norm of $V$ has been factored in the definition of $E$, this  choice ensures $E(t)\geq 0$. Combining 
\eqref{e1} and \eqref{e4}, we obtain
\[
\int w_t^2\eta\,dx+E'(t)
\leq C\int\left(|\nabla w|^2+w^2\right)\eta\,dx.
\]
Integrating the above differential inequality  from $\tau$ to $0$,
where $\tau\in(-T+1/2,-T+1)$, we obtain
\begin{equation}\label{e5}
\int_{\tau}^{0}\int w_t^2\eta\,dx\,dt
+E(0)-E(\tau)
\leq C\int_{\tau}^{0}E(t)\,dt.
\end{equation}
Since $E(0)\geq 0$, this gives
\begin{equation}\label{e7}
\int_{\tau}^{0}\int w_t^2\eta\,dx\,dt
\leq E(\tau)+C\int_{\tau}^{0}E(t)\,dt.
\end{equation}

We now choose $\tau\in(-T+1/2,-T+1)$ such that
\[
E(\tau)\leq
2\int_{-T+1/2}^{-T+1}E(t)\,dt.
\]
With this choice of $\tau$, it follows from
\eqref{e7} that
\begin{align*}
\int_{-T+1}^{0}\int w_t^2\eta\,dx\,dt
&\leq E(\tau)+C\int_{\tau}^{0}E(t)\,dt\\
&\leq C\int_{-T+1/2}^{0}E(t)\,dt\\
&\leq C\int_{-T+1/2}^{0}
\int\left(|\nabla w|^2+w^2\right)\eta\,dx\,dt.
\end{align*}
Finally using  \eqref{e2}, we obtain
\begin{equation}\label{e8}
\int_{-T+1}^{0}\int w_t^2\eta\,dx\,dt
\leq C\int_{-T}^{0}\int w^2\eta\,dx\,dt.
\end{equation}
We emphasize that the constant $C$ is independent
of $T$.

The preceding computations can be justified by
standard spatial cut-off, using the growth assumption
on $u$ and the exponential decay of $\eta$.

\emph{Step 2: Iterative estimates on higher order time derivatives}

As previously noted, $\partial_t^k w$ exists to any order and satisfies the same equation as $w$, 
therefore applying  \eqref{e8} successively, losing one unit of time at each step, gives for $t_0\le0$ and $k\ge0$
\begin{align}
 \int_{t_0-1}^{t_0}\int |\partial_t^k u|^2\eta
 &\le C^k\int_{t_0-k-1}^{t_0}\int u^2\eta\notag\\
 &\le C^{k+1}(k+1)e^{2b\sqrt{k+1}+2b\sqrt{|t_0|}}.
 \label{r1}
\end{align}
Here we used $\sqrt{|t_0|+k+1}\le\sqrt{|t_0|}+\sqrt{k+1}$.  Next note that 
\begin{equation}\label{ri2}
 \int_{t_0-1}^{t_0}\int |\partial_t^k u|^2\eta \geq e^{-2 a(|x|+2)} \int_{t_0-1}^{t_0} \int_{B_{1}(x)} |\partial_t^k u|^2.\end{equation}
 Over here we used that on  $B_1(x)$, $\eta$ is bounded below by $e^{-2a(|x|+2)}$,
 \eqref{r1} and \eqref{ri2} combined with standard  Moser type estimates gives\begin{equation}\label{ti1}
 |\partial_t^k u(x,t)|\le K^{k+1}e^{a|x|+b\sqrt{|t|}},\qquad t<0.
\end{equation}
% The identity
%\[
% \Delta_x\partial_t^k u(\cdot,0)=\partial_t^{k+1}u(\cdot,0)+V\partial_t^k u(\cdot,0)
%\]
%ollows by testing the differentiated equation in space and passing to the terminal time. 
Estimate \eqref{ti1} holds also at $t=0$.
 We note that the fixed time loss per differentiation is precisely where ancientness of the solution  is used.

\emph{Step 3. Elliptic lifting.}
Motivated by the elliptic reduction employed by Lin
in \cite{L}, we now construct a global solution to
the elliptic equation
\begin{equation}\label{life}
\Delta_x W+W_{yy}-V(x)W=0
\end{equation}
in $\mathbb R^{n+1}$ satisfying the boundary data
\begin{equation}\label{bd}
W(x,0)=u(x,0),\qquad W_y(x,0)=0.
\end{equation}
Unlike the construction in \cite{L}, which relies
on eigenfunction expansions and the Fourier transform
in time, our construction is based on a power series
in the additional variable $y$. As we shall see below, the estimate \eqref{ti1} which is a consequence of 
the ancientness of $u$ plays a crucial role in ensuring
the global convergence of this series and in controlling
the growth of $W$.

To motivate the construction, we first formally seek
a solution to \eqref{life} of the form
\[
W(x,y)=\sum_{j=0}^{\infty}\frac{y^j}{j!}a_j(x).
\]
Substituting the above expression into
\eqref{life} and comparing the coefficients
 of $y$, we find
\begin{equation}\label{lift_recurrence}
a_{j+2}=-(\Delta_x-V)a_j,
\qquad j=0,1,2,\ldots.
\end{equation}
Furthermore, \eqref{bd} 
requires that
\[
a_0(x)=u(x,0),\qquad a_1(x)=0.
\]
Consequently, all the odd coefficients vanish.

On the other hand, since
\[
(\Delta_x-V)u=u_t,
\]
and since $V$ is independent of time, we have
\begin{equation}\label{time_recurrence}
(\Delta_x-V)\partial_t^ku
=\partial_t^{k+1}u
\end{equation}
for every nonnegative integer $k$.
Thus, in view of \eqref{lift_recurrence},
we formally obtain
\[
\begin{aligned}
a_2(x)&=-u_t(x,0),\\
a_4(x)&=u_{tt}(x,0),\\
a_6(x)&=-u_{ttt}(x,0),
\end{aligned}
\]
and, more generally,
\[
a_{2k}(x)=(-1)^k\partial_t^ku(x,0).
\]

Thus we define
\begin{equation}\label{ls}
W(x,y)=\sum_{k=0}^{\infty}
\frac{(-1)^ky^{2k}}{(2k)!}
\partial_t^ku(x,0).
\end{equation}

We next show that the series in
\eqref{ls} converges globally.
Recall from Step 2 that
\begin{equation}\label{ti}
|\partial_t^ku(x,0)|
\leq K^{k+1}e^{a|x|}
\end{equation}
for some $K\geq 1$ independent of $k$ and $x$.
Consequently,
\[
\begin{aligned}
\sum_{k=0}^{\infty}
\frac{|y|^{2k}}{(2k)!}
|\partial_t^ku(x,0)|
&\leq Ke^{a|x|}
\sum_{k=0}^{\infty}
\frac{K^k|y|^{2k}}{(2k)!}\\
&=Ke^{a|x|}\cosh(\sqrt K |y|)\\
&\leq Ke^{a|x|+\sqrt K|y|}.
\end{aligned}
\]
In particular, the series converges absolutely
and locally uniformly in $\mathbb R^{n+1}$.
Moreover, we obtain the growth estimate
\begin{equation}\label{leg}
|W(x,y)|\leq Ce^{C(|x|+|y|)}.
\end{equation}
From the construction, it is  seen that $W$ satisfies \eqref{life} and obeys the boundary conditions \eqref{bd} provided the $x$- differentiation of the series can be justified. To justify the spatial differentiation of the series,
we consider the partial sums
\[
W_N(x,y)=\sum_{k=0}^N
\frac{(-1)^ky^{2k}}{(2k)!}\partial_t^ku(x,0).
\]
Since $W_N\to W$ locally uniformly, we have
\[
\Delta_xW_N\to\Delta_xW
\quad\text{in }\mathcal D'(\mathbb R^{n+1}).
\]
On the other hand, using the equation satisfied by
the successive time derivatives of $u$, we obtain
\[
(\Delta_x-V)W_N
=
\sum_{k=0}^N
\frac{(-1)^ky^{2k}}{(2k)!}
\partial_t^{k+1}u(x,0).
\]
In view of the bounds \eqref{ti} established in
Step 2, the series on the right-hand side converges
locally uniformly in $\mathbb R^{n+1}$.
Consequently,
\[
(\Delta_x-V)W
=
\sum_{k=0}^{\infty}
\frac{(-1)^ky^{2k}}{(2k)!}
\partial_t^{k+1}u(x,0)
\]
in the sense of distributions.
Combining this with the fact that $W_{yy}$  can be obtained by term by term differentiation of the series \eqref{ls},
 we conclude that
\[
\Delta_xW+W_{yy}-VW=0
\]
in the distributional sense in $\mathbb R^{n+1}$.
The higher  regularity of $W$ now follows from
standard interior elliptic regularity estimates. This finishes the proof. 
%The terminal trace identity just proved permits termwise application of $\Delta_x$ in distributions: the resulting series converges locally uniformly after replacing $\Delta_x\partial_t^ku$ by $\partial_t^{k+1}u+V\partial_t^ku$ (locally in $L^2$ if $V$ is merely bounded). The series for $W_{ss}$ cancels the terms involving $\partial_t^{k+1}u$. Thus $\Delta_{x,s}W=VW$, and the two Cauchy data in \eqref{ell} follow directly from the even series. This proves the lemma.
\end{proof}

\section{Propagation of smallness from the hyperplane}\label{s:p}

We first introduce some notation. For $x_0\in\mathbb R^n$,
we let $X_0=(x_0,0)\in\mathbb R^{n+1}$ and denote by
\[
B_r(x_0)
=\{x\in\mathbb R^n:|x-x_0|<r\}
\]
and
\[
\mathbb B_r(X_0)
=\{(x,y)\in\mathbb R^{n+1}:
|x-x_0|^2+y^2<r^2\}
\]
the balls of radius $r$ in $\mathbb R^n$ and
$\mathbb R^{n+1}$, respectively. Furthermore, we let
\[
\mathbb B_r^+(X_0)=B_r(X_0)\cap\{y>0\},
\]
and denote the flat portion of the boundary of
$\mathbb B_r^+(X_0)$ by
\[
\Gamma_r(X_0)=B_r(x_0)\times\{0\}.
\]
Whenever $x_0=0$, we simply write $B_r$, $\mathbb B_r$,
 and $\Gamma_r$, respectively.

Our objective in this section is to establish
a quantitative estimate that allows us to transfer
the decay information on the restriction of $W$
to the hyperplane $\{y=0\}$ to the lifted solution
$W$ in the ambient space $\mathbb R^{n+1}$.
To this end, we make use of the quantitative
version of Cauchy's uniqueness theorem established
by Lin in \cite[Lemma 4.3]{L1}.
Our propagation of smallness estimate is as follows. 

\begin{lemma}\label{bbd}
Let $W$ be a solution to
\[
\Delta_{x,y}W-V(x)W=0
\quad\text{in }\mathbb R^{n+1},
\]
where $V\in L^\infty(\mathbb R^n)$. Suppose that
$W$ is even in the additional variable $y$.
Then there exist constants $C>0$ and
$\theta\in(0,1)$, depending only on $n$ and
$||V||_{L^\infty}$, such that
\begin{align}\label{ps}
&||W||_{L^2(\mathbb B_{1/2}(x_0,0))}\leq C
\|W(\cdot,0)\|_{L^2(B_1(x_0))}^{\theta}
\|W\|_{L^2(\mathbb B_2(x_0,0))}^{1-\theta},
\end{align}
for every $x_0\in \Rn$.
\end{lemma}
\begin{proof}
By translation in $x$, it suffices to consider $x_0=0$.
Set
\[
v(x)=W(x,0),\qquad
A=\|v\|_{L^2(B_1)},\qquad
D=\|W\|_{L^2(\mathbb B_2)},\qquad
M=\|V\|_{L^\infty}.
\]
We may assume that $D>0$, since otherwise the
desired estimate is trivial.

By the standard interior elliptic estimate and
the equation satisfied by $W$, we have
\begin{align}\label{elp}
\|W\|_{H^2(\mathbb B_{3/2})}
&\leq C\left(
\|\Delta W\|_{L^2(\mathbb B_2)}
+\|W\|_{L^2(\mathbb B_2)}
\right)\\
&\leq C(1+M)D.\notag
\end{align}
Consequently, by the local trace estimate and
\eqref{elp}, we obtain
\[
\|v\|_{H^{3/2}(B_1)}
\leq C\|W\|_{H^2(\mathbb B_{3/2})}
\leq CD,
\]
where henceforth $C$ is allowed to depend on $M$.

Interpolating between $L^2$ and $H^{3/2}$,
we obtain
\begin{equation}\label{trp}
\|v\|_{H^1(B_{3/4})}
\leq C
\|v\|_{L^2(B_1)}^{1/3}
\|v\|_{H^{3/2}(B_1)}^{2/3}
\leq CA^{1/3}D^{2/3}.
\end{equation}

By evenness in $y$ and interior regularity,
we have $W_y=0$ on $\Gamma_{3/4}$.
Applying the quantitative Cauchy uniqueness
estimate in \cite[Lemma 4.3]{L1} to $W/D$
in $\mathbb B_1^+$, we obtain
\begin{equation}\label{lc}
\|W\|_{L^2(\mathbb B_{1/2}^+)}
\leq C\|v\|_{H^1(B_{3/4})}^\alpha
D^{1-\alpha}
\end{equation}
for some $\alpha\in(0,1)$.
Substituting \eqref{trp} into \eqref{lc} yields
\[
\|W\|_{L^2(\mathbb B_{1/2}^+)}
\leq CA^{\alpha/3}D^{1-\alpha/3}.
\]
Finally, by evenness in $y$, we have
\[
\|W\|_{L^2(\mathbb B_{1/2})}
=\sqrt{2}\,
\|W\|_{L^2(\mathbb B_{1/2}^+)}.
\]
This proves \eqref{ps} with $\theta=\alpha/3$.
\end{proof}

The preceding lemma will be used in the proof of
Theorem~\ref{main} to transfer the decay information
on $u(\cdot,0)$ to the lifted solution $W$.

\section{The quantitative three-ball inequality}\label{s:4}

In this section, we establish the quantitative
three-ball inequality stated in Proposition~\ref{threeball}
below by making use of the Carleman estimate of
Lin and Wang in \cite{LW}. An alternative approach
to deriving such an inequality is based on the
frequency function method of Garofalo and Lin
\cite{GL}; see, for instance, \cite{Zhu}.

More precisely, we employ the Carleman estimate
in \cite[Lemma 2.1, (2.4)]{LW} in dimension $d=n+1$,
with the Laplacian as the principal part and
real-valued potential $q=-U$.

A generic point in $\R^{n+1}$ will be denoted by $X$ in the ensuing discussion.
Let $r_1$ be the radius as in that  lemma. Set
\[
 \psi(r)=\log r+2\log|\log r|,\qquad
 \varphi_\beta(X)=e^{-\beta\psi(|X|)}.
\]
As in \cite{LW}, fix $a>1$ so that $2/a<\min\{r_1,e^{-4}\}$. 
Let $h,\gamma\in(0,1/2)$ be two parameters,
to be specified later. Our objective is to
establish a three-ball inequality involving
the concentric balls
\[
\mathbb B_{h/a}\subset \mathbb B_{1/a}\subset \mathbb B_{(1+\gamma)/a}.
\]
We note that $\gamma/a$ is the thickness of
the annular region
\[
\mathbb B_{(1+\gamma)/a}\setminus\overline{\mathbb B_{1/a}}.
\]
It is to be noted that  the precise dependence of
the interpolation exponent on $\gamma$ will
play a crucial role in the subsequent
bootstrapping/chain of balls  argument.
We use the following Carleman estimate as in  \cite[Lemma 2.1]{LW}.
\begin{align}\label{carleman}
 &\beta\int \varphi_\beta^2|\log |X||^{-2}|X|^{-d}
 (|X|^2|\nabla v|^2+|v|^2)\,dX\\
 &\qquad\le C\int \varphi_\beta^2|X|^{4-d}|(\Delta-U)v|^2\,dX,\notag
\end{align}
for $v$ supported in $\mathbb B_{r_1}\setminus\{0\}$ and $\beta\geq\beta_0=CK\ge1$, where
\[
 K=1+(\|U\|_\infty+\|\nabla U\|_\infty)^{1/2}.
\]
In what follows, we only consider test functions $v$
supported in $\mathbb B_{(1+\gamma)/a}\setminus\{0\}$,
and the norms of $U$ appearing in the Carleman estimate
are taken over $\mathbb B_{(1+\gamma)/a}$.

For $0<h<1/4$ and $0<\gamma<1/2$, we introduce
the following quantities:
\begin{equation}\label{defa}
\begin{aligned}
a_h&=\psi(1/a)-\psi(h/(4a)),\\
b_\gamma&=\psi((1+\gamma/4)/a)-\psi(1/a),\\
\vartheta&=\frac{b_\gamma}{a_h+b_\gamma}.
\end{aligned}
\end{equation}
We are now in a position to establish the quantitative
three-ball inequality needed in the subsequent
bootstrapping argument.

\begin{prop}[Three-ball inequality]\label{threeball}
Let $\widetilde W$ be a solution to
\[
\Delta\widetilde W=U\widetilde W
\quad\text{in }\mathbb B_{(1+\gamma)/a},
\]
where $0<h<1/4$ and $0<\gamma<1/2$.
Then
\begin{align}\label{3ball}
\int_{\mathbb B_{1/a}}|\widetilde W|^2\,dX
&\leq 2P e^{2\beta_0a_h}
\left(\int_{\mathbb B_{h/a}}
|\widetilde W|^2\,dX\right)^\vartheta\\
&\quad\times
\left(\int_{\mathbb B_{(1+\gamma)/a}}
|\widetilde W|^2\,dX\right)^{1-\vartheta},\notag
\end{align}
where $a_h$ and $\vartheta$ are as in \eqref{defa},
$\beta_0=CK\geq1$, and
\[
P=C(1+K^2)(h^{-d}+\gamma^{-4}).
\]
Here $C$ is independent of $h$, $\gamma$ and $U$.
\end{prop}

\begin{proof}
We follow the cutoff argument in
\cite[Section 3, (3.5)--(3.16)]{LW}.
For notational convenience, let
\[
A_0=\int_{\mathbb B_{h/a}}|\widetilde W|^2\,dX,
\qquad
B_0=\int_{\mathbb B_{1/a}}|\widetilde W|^2\,dX,
\]
and
\[
D_0=\int_{\mathbb B_{(1+\gamma)/a}}
|\widetilde W|^2\,dX.
\]

Choose a smooth radial cutoff function $\eta$,
with $0\leq\eta\leq1$, such that
\[
\eta(X)=
\begin{cases}
0,& |X|\leq h/(4a),\\
1,& h/(2a)\leq |X|\leq(1+\gamma/4)/a,\\
0,& |X|\geq(1+\gamma/2)/a.
\end{cases}
\]
The derivatives of $\eta$ are supported in the
two annular regions
\[
E_{in}=\{h/(4a)<|X|<h/(2a)\}
\]
and
\[
E_{out}=\{(1+\gamma/4)/a<|X|<(1+\gamma/2)/a\}.
\]
The geometry of the three concentric balls is
illustrated in  the figure below.

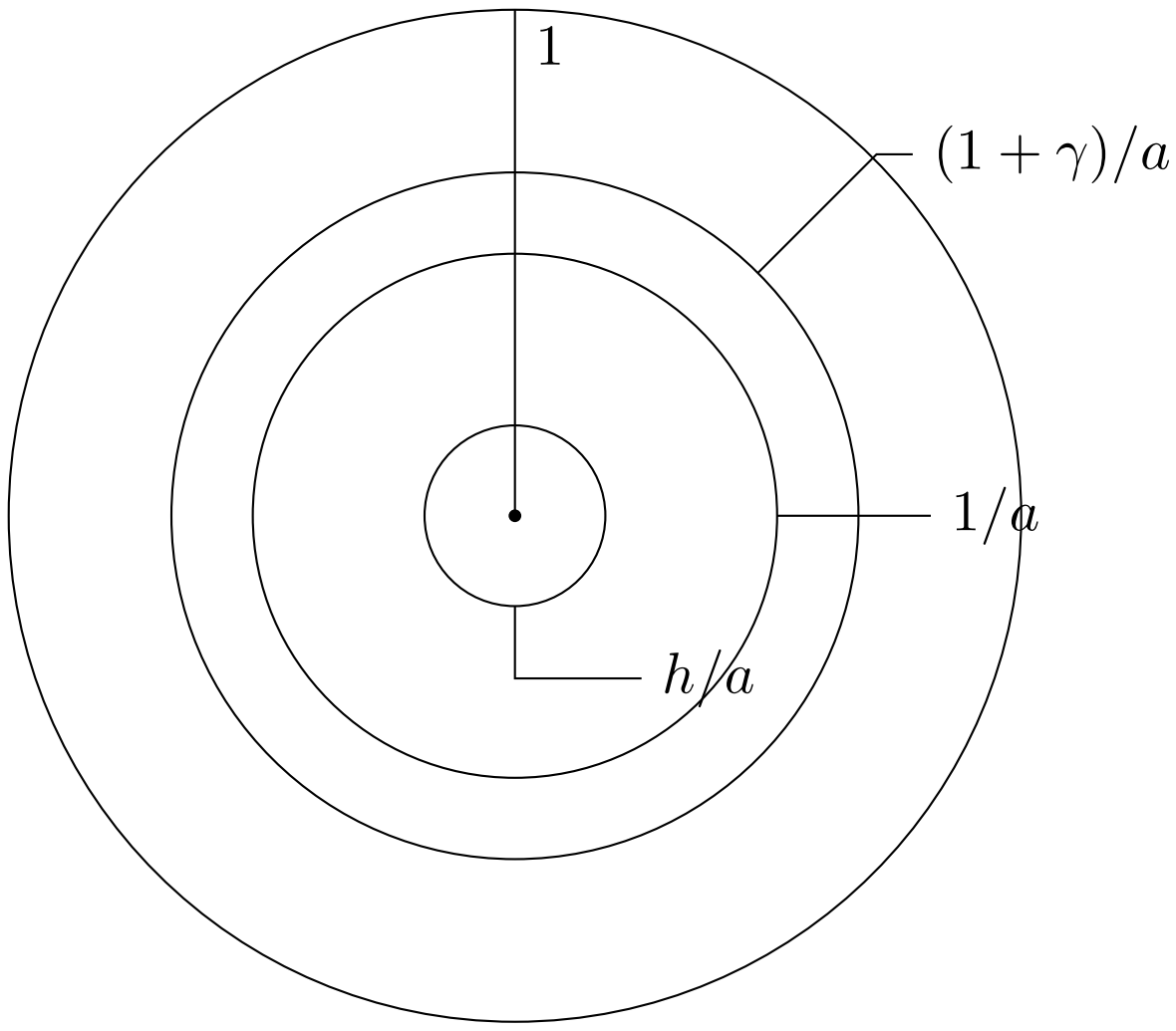
\begin{figure}[htbp]
\centering
\begin{tikzpicture}[scale=1.2]

\draw (0,0) circle (2.8);
\draw (0,0) circle (1.9);
\draw (0,0) circle (1.45);
\draw (0,0) circle (0.5);

\fill (0,0) circle (1pt);

\draw[thin] (0,0)--(0,2.8);
\node[right] at (0,2.6) {$1$};

\draw[thin] (45:1.9)--(2,2)--(2.2,2);
\node[right] at (2.2,2) {$(1+\gamma)/a$};

\draw[thin] (0:1.45)--(2.3,0);
\node[right] at (2.3,0) {$1/a$};

\draw[thin] (0,-0.5)--(0,-0.9)--(0.7,-0.9);
\node[right] at (0.7,-0.9) {$h/a$};

\end{tikzpicture}
\caption{Geometry of the three-ball inequality
.}
\label{cutoff}
\end{figure}

Since $a$ is fixed, its dependence can be absorbed
into the constant $C$. We thus have
\[
|\nabla\eta|\leq
\begin{cases}
Ch^{-1},&\text{in }E_{in},\\
C\gamma^{-1},&\text{in }E_{out},
\end{cases}
\]
and
\[
|\Delta\eta|\leq
\begin{cases}
Ch^{-2},&\text{in }E_{in},\\
C\gamma^{-2},&\text{in }E_{out}.
\end{cases}
\]

We now apply the Carleman estimate
\eqref{carleman} to $v=\eta\widetilde W$.
Since $\Delta\widetilde W=U\widetilde W$, we have
\[
(\Delta-U)(\eta\widetilde W)
=2\nabla\eta\cdot\nabla\widetilde W
+\widetilde W\Delta\eta.
\]
Consequently, the right-hand side of
\eqref{carleman} is bounded by
\[
C\int_{E_{in}\cup E_{out}}
\varphi_\beta^2|X|^{4-d}
\left(
|\nabla\eta|^2|\nabla\widetilde W|^2
+|\Delta\eta|^2|\widetilde W|^2
\right)\,dX.
\]

We first estimate the contribution from the inner
annular region $E_{in}$. Since $\psi$ is increasing, we have 
\[
\varphi_\beta^2(X)
\leq e^{-2\beta\psi(h/(4a))}
\quad\text{in }E_{in}.
\]
Moreover, $|X|\sim h$ in $E_{in}$, thus using energy type inequality 
\begin{align}\label{ca1}
\int_{E_{in}}|\nabla\widetilde W|^2\,dX
&\leq C(h^{-2}+\|U\|_\infty)A_0,\end{align}
we obtain

\begin{align}\label{in}
&C\int_{E_{in}}
\varphi_\beta^2|X|^{4-d}
\left(
|\nabla\eta|^2|\nabla\widetilde W|^2
+|\Delta\eta|^2|\widetilde W|^2
\right)\,dX\\
&\qquad\leq
Ce^{-2\beta\psi(h/(4a))}h^{4-d}
\left[
h^{-2}(h^{-2}+\|U\|_\infty)+h^{-4}
\right]A_0\notag\\
&\qquad\leq
Ce^{-2\beta\psi(h/(4a))}
h^{-d}(1+K^2)A_0.\notag
\end{align}

Similarly, in the outer annular region $E_{out}$,
we have
\[
\varphi_\beta^2(X)
\leq e^{-2\beta\psi((1+\gamma/4)/a)}.
\]
Since $|X|\sim 1$ in $E_{out}$, with constants
depending on $a$, it follows from
\begin{align}\label{ca2}
\int_{E_{out}}|\nabla\widetilde W|^2\,dX
&\leq C(\gamma^{-2}+\|U\|_\infty)D_0,\end{align}
that

\begin{align}\label{out}
&C\int_{E_{out}}
\varphi_\beta^2|X|^{4-d}
\left(
|\nabla\eta|^2|\nabla\widetilde W|^2
+|\Delta\eta|^2|\widetilde W|^2
\right)\,dX\\
&\qquad\leq
Ce^{-2\beta\psi((1+\gamma/4)/a)}
\left[
\gamma^{-2}(\gamma^{-2}+\|U\|_\infty)
+\gamma^{-4}
\right]D_0\notag\\
&\qquad\leq
Ce^{-2\beta\psi((1+\gamma/4)/a)}
(1+K^2)\gamma^{-4}D_0.\notag
\end{align}

To estimate the left-hand side of \eqref{carleman}
from below, we note that $\eta\equiv 1$ in the
annular region
\[
h/(2a)<|X|<1/a,
\]
and, by the monotonicity of $\psi$, we have
\[
\varphi_\beta^2(X)
\geq e^{-2\beta\psi(1/a)}
\]
in this region. Furthermore, the factor
$|X|^{-d}|\log|X||^{-2}$ is bounded below by
a positive constant independent of $h$.
Consequently, upon discarding the gradient term
on the left-hand side of \eqref{carleman} and
using \eqref{in} and \eqref{out} to estimate
the right-hand side, we obtain
\begin{align*}
&\beta e^{-2\beta\psi(1/a)}
\int_{\mathbb B_{1/a}\setminus
\mathbb B_{h/(2a)}}|\widetilde W|^2\,dX\\
&\qquad\leq
C(1+K^2)\Big(
e^{-2\beta\psi(h/(4a))}h^{-d}A_0
+e^{-2\beta\psi((1+\gamma/4)/a)}
\gamma^{-4}D_0
\Big).
\end{align*}Dividing by $\beta e^{-2\beta\psi(1/a)}$,
using the fact that $\beta\geq1$, and recalling
the definitions of $a_h$ and $b_\gamma$, we obtain
\begin{align*}
\int_{\mathbb B_{1/a}\setminus
\mathbb B_{h/(2a)}}|\widetilde W|^2\,dX
\leq C(1+K^2)\Big(
&h^{-d}e^{2\beta a_h}A_0+\gamma^{-4}e^{-2\beta b_\gamma}D_0
\Big).
\end{align*}
Adding the integral $\int_{\mathbb B_{h/(2a)}}|\widetilde W|^2\,dX$   to both
sides in the above inequality and noting that
\[
\int_{\mathbb B_{h/(2a)}}|\widetilde W|^2\,dX
\leq A_0,
\]
we conclude that
\begin{equation}\label{cut1}
B_0\leq
P\left(e^{2\beta a_h}A_0
+e^{-2\beta b_\gamma}D_0\right),
\end{equation}
for every $\beta\geq\beta_0$, where
\[
P=C(1+K^2)(h^{-d}+\gamma^{-4}).
\]

We next estimate the quantities \(a_h\) and \(b_\gamma\). To this end, we observe that, by the definition of \(\psi\),
\begin{equation}\label{wd}
\frac{1}{2}\le r\psi'(r)=1+\frac{2}{\log r}\le 1
\qquad (0<r<2/a),
\end{equation}
where we have used the assumption \(2/a< e^{-4}\).
By integrating $\psi'$ 
 we obtain
\[
\begin{aligned}
a_h
&=\int_{h/4a}^{1/a}\psi'(r)\,dr,\\
b_\gamma
&=\int_{1/a}^{(1+\gamma/4)/a}\psi'(r)\,dr.
\end{aligned}
\]
Consequently using \eqref{wd} we find
\[
\frac{1}{2}\log(4/h)\leq a_h\leq\log(4/h)
\]
and
\[
\frac{1}{2}\log(1+\gamma/4)
\leq b_\gamma\leq\log(1+\gamma/4).
\]
In particular,
\begin{equation}\label{dv}
a_h\approx\log(4/h),
\qquad
b_\gamma\approx\gamma.
\end{equation}

We now derive the desired three-ball inequality
from \eqref{cut1} by an appropriate choice of the
Carleman parameter $\beta$.

If $A_0=0$, then by letting $\beta\to\infty$ in
\eqref{cut1}, we obtain $B_0=0$, and hence
\eqref{3ball} follows. We may therefore assume
that $0<A_0\leq D_0$.

In order to balance the two terms on the right-hand
side of \eqref{cut1}, we choose $\beta_*$ such that
\[
e^{2\beta_*a_h}A_0
=e^{-2\beta_*b_\gamma}D_0,
\]
i.e.,
\[
\beta_*=
\frac{\log(D_0/A_0)}{2(a_h+b_\gamma)}.
\]
Recalling that
\[
\vartheta=\frac{b_\gamma}{a_h+b_\gamma},
\]
we note that
\[
e^{2\beta_*a_h}A_0
=e^{-2\beta_*b_\gamma}D_0
=A_0^\vartheta D_0^{1-\vartheta}.
\]

To ensure that the Carleman parameter is admissible,
we let
\[
\beta=\max\{\beta_*,\beta_0\}.
\]
Since $\beta_*\geq0$, it follows that
\[
0\leq\beta-\beta_*\leq\beta_0.
\]
Consequently, we have
\[
\begin{aligned}
e^{2\beta a_h}A_0
&=e^{2(\beta-\beta_*)a_h}
e^{2\beta_*a_h}A_0\\
&\leq e^{2\beta_0a_h}
A_0^\vartheta D_0^{1-\vartheta},
\end{aligned}
\]
whereas
\[
e^{-2\beta b_\gamma}D_0
\leq e^{-2\beta_*b_\gamma}D_0
=A_0^\vartheta D_0^{1-\vartheta}.
\]
Substituting these estimates into \eqref{cut1},
we obtain
\[
B_0\leq
2P e^{2\beta_0a_h}
A_0^\vartheta D_0^{1-\vartheta}.
\]
Recalling the definitions of $A_0$, $B_0$ and $D_0$,
we arrive at the desired three-ball inequality
\eqref{3ball}. This completes the proof.
\end{proof}

\section{Non-degeneracy estimate for the lifted function $W$ at infinity}\label{s:5}
We now establish a quantitative lower bound at infinity
for the lifted solution $W$. To this end, we suitably
adapt the bootstrapping argument of Lin and Wang
in \cite{LW}.
\begin{prop}\label{esW}
Let $W\not\equiv0$ be a solution to
\[
\Delta_{x,y}W=V(x)W
\quad\text{in }\R^{n+1},
\]
where $V\in C^1(\Rn;\R)$ satisfies
\[
|V(x)|\leq M\quad\text{in }\R^n,
\qquad
|\nabla V(x)|\leq \frac{M}{|x|}
\quad\text{for }|x|\geq1.
\]
Suppose, in addition, that
\[
|W(x,y)|\leq C_0e^{C_0(|x|+|y|)}
\quad\text{in }\R^{n+1}.
\]
Then, with $\rho=1/2$, for every $\eta_0>0$,
there exist constants $C,R_0>0$ such that
\begin{equation}\label{esW1}
\inf_{|x_0|=R}
\int_{\mathbb B_\rho(x_0,0)}|W|^2\,dX
\geq \exp\left(-CR^{1+\eta_0}\right)
\qquad\text{for all }R\geq R_0.
\end{equation}
\end{prop}
\begin{proof}
\emph{Step 1: Rescaling and estimates on the rescaled potential.}
We first note that the gradient decay assumption on $V$
is with respect to the original spatial variables $x$,
rather than the augmented variables $(x,y)$.
Consequently, \cite[Theorem 1.1]{LW} cannot be directly
applied to $W$. We circumvent this difficulty by
choosing the rescaling balls appropriately.

Fix a unit vector $e\in\Rn$ and let
\[
0<\delta<\min\{1/4,\eta_0/4\}.
\]
Throughout the proof, $a>1$ denotes the fixed constant
chosen in the preceding section, so that
\[
\frac{2}{a}<\min\{r_1,e^{-4}\}.
\]
For $R$ sufficiently large, we set
\[
S=R^{1-\delta},\qquad
X_R=(Re,0),\qquad X_S=(Se,0),
\]
and
\[
L=R-\frac{S}{2},\qquad
\gamma=\frac{S}{4R}.
\]
We note that
\begin{equation}\label{m1}
L(1+\gamma)
=R-\frac{S}{4}-\frac{S^2}{8R}
\leq R-\frac{S}{4}.
\end{equation}
Consequently, for every
$(x,s)\in\mathbb B_{L(1+\gamma)}(X_R)$, we have
\begin{equation}\label{m2}
\begin{aligned}
|x|
&\geq R-|x-Re|\\
&\geq R-|(x,s)-X_R|\\
&\geq \frac{S}{4}.
\end{aligned}
\end{equation}
This observation allows us to exploit the gradient
decay assumption on $V$ throughout the ball
$\mathbb B_{L(1+\gamma)}(X_R)$.

Furthermore, for $R$ sufficiently large so that
$S/2>\rho$, we have
\[
|X_R-X_S|+\rho
=R-S+\rho
<R-\frac{S}{2}=L.
\]
Consequently,
\begin{equation}\label{incl}
\mathbb B_\rho(X_S)\subset\mathbb B_L(X_R).
\end{equation}
The geometry of the rescaling balls is illustrated
in Figure~\ref{fig:projection}.

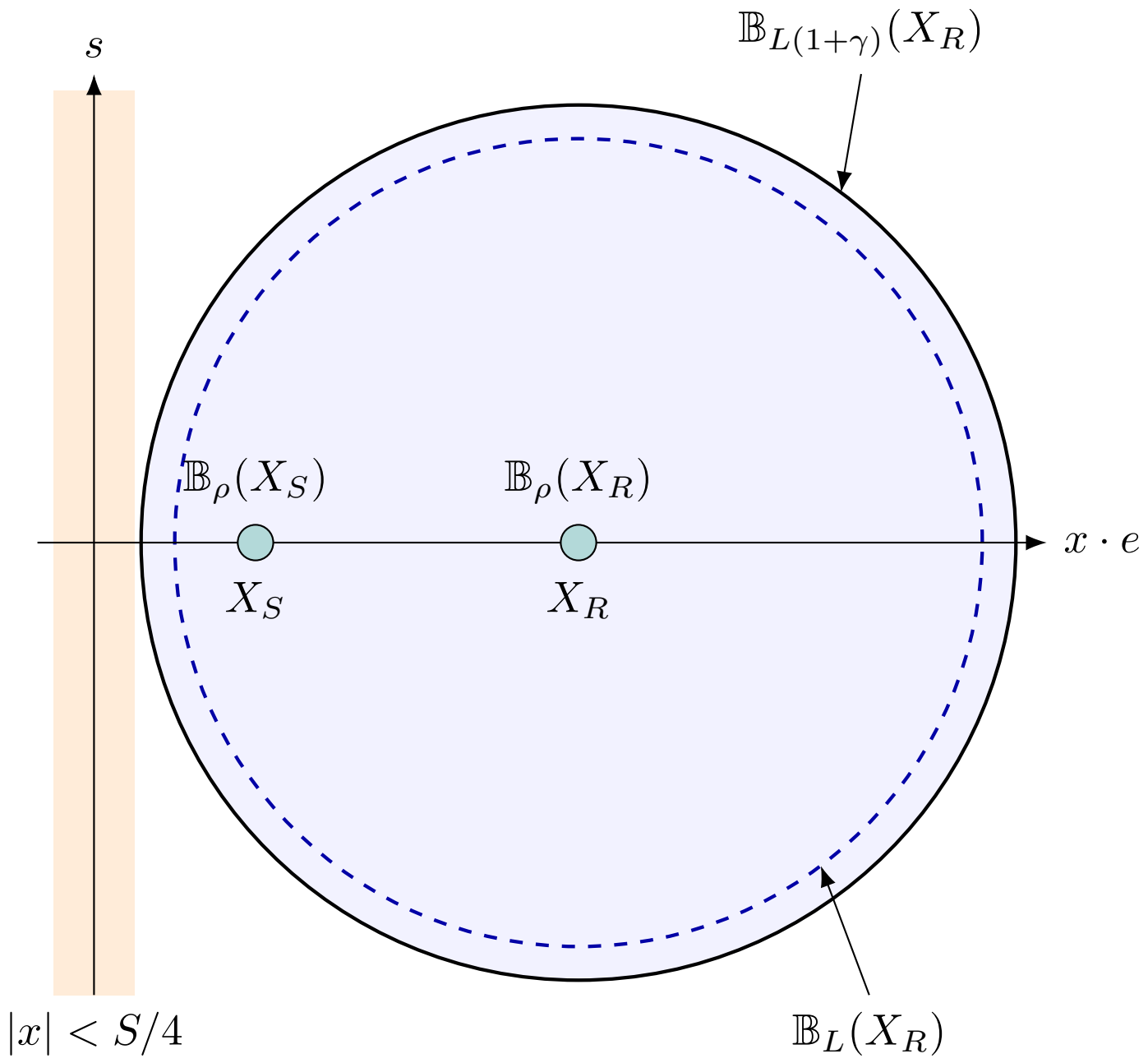
\begin{figure}[htbp]
\centering
\begin{tikzpicture}[scale=.65,>=Latex,font=\small]

\fill[orange!15] (-.5,-5.6) rectangle (.5,5.6);
\fill[blue!5] (6,0) circle (5.416667);

\draw[thick] (6,0) circle (5.416667);
\draw[blue!65!black,dashed,thick] (6,0) circle (5);

\draw[->] (0,-5.6)--(0,5.8) node[above] {$s$};
\draw[->] (-.7,0)--(11.8,0) node[right] {$x\cdot e$};

\foreach \x/\lab in {2/S,6/R}{
    \fill[teal!30] (\x,0) circle (.22);
    \draw (\x,0) circle (.22);
    \node[below] at (\x,-.28) {$X_{\lab}$};
    \node[above] at (\x,.28) {$\mathbb B_\rho(X_{\lab})$};
}

\draw[->] (9.5,5.8)
node[above] {$\mathbb B_{L(1+\gamma)}(X_R)$}
-- (9.25,4.333333);

\draw[->] (9.6,-5.6)
node[below] {$\mathbb B_L(X_R)$}
-- (9,-4);

\node[below] at (0,-5.6) {$|x|<S/4$};

\end{tikzpicture}
\caption{Geometry of the rescaled balls.}
\label{fig:projection}
\end{figure}

We now define the rescaled function and potential by
\[
\widetilde W(x,y)=W(Re+aLx,aLy),
\qquad
U(x,y)=(aL)^2V(Re+aLx).
\]
Then
\[
\Delta\widetilde W=U\widetilde W
\quad\text{in }\mathbb B_{(1+\gamma)/a}.
\]
Moreover, by virtue of \eqref{m2}, we have
\[
|Re+aLx|\geq S/4
\quad\text{for every }
(x,y)\in\mathbb B_{(1+\gamma)/a}.
\]
Thus, for $R$ sufficiently large so that $S/4\geq1$,
the assumptions on $V$ yield
\begin{align*}
\|U\|_\infty
&\leq M(aL)^2
\leq CR^2,\\
\|\nabla U\|_\infty
&\leq \frac{4M(aL)^3}{S}
\leq CR^{2+\delta},
\end{align*}
where the norms are taken over
$\mathbb B_{(1+\gamma)/a}$.
Here we have used the fact that $a$ is fixed
and $L\sim R$.

Consequently, the threshold $\beta_0$ for the
Carleman parameter in \eqref{carleman} satisfies
\begin{equation}\label{thre}
\beta_0
=C\left(1+
(\|U\|_\infty+\|\nabla U\|_\infty)^{1/2}
\right)
\leq CR^{1+\delta/2}.
\end{equation}
\medskip
\noindent
\emph{Step 2: Application of the three-ball inequality
at scale $R$.}
We set
\[
h=\frac{\rho}{L}
\]
and, for notational convenience, define
\[
I_e(r)=\int_{\mathbb B_\rho(re,0)}|W|^2\,dX.
\]
Since $L\sim R$, we have $h<1/4$ for all
sufficiently large $R$.

Under the rescaling introduced in Step 1, the
three concentric balls
\[
\mathbb B_{h/a},\qquad
\mathbb B_{1/a},\qquad
\mathbb B_{(1+\gamma)/a}
\]
correspond, in the original coordinates, to
\[
\mathbb B_\rho(X_R),\qquad
\mathbb B_L(X_R),\qquad
\mathbb B_{L(1+\gamma)}(X_R),
\]
respectively.

Applying Proposition~\ref{threeball} to
$\widetilde W$ and reverting to the original
coordinates, we obtain
\begin{align}\label{three1}
\int_{\mathbb B_L(X_R)}|W|^2\,dX
&\leq 2P e^{2\beta_0a_h}
\left(\int_{\mathbb B_\rho(X_R)}
|W|^2\,dX\right)^\vartheta\\
&\quad\times
\left(\int_{\mathbb B_{L(1+\gamma)}(X_R)}
|W|^2\,dX\right)^{1-\vartheta}.\notag
\end{align}
Here we have used the fact that the Jacobian
factor $(aL)^d$ cancel, since the interpolation
exponents sum to one.

We next estimate the last factor on the
right-hand side of \eqref{three1}.
For every $(x,y)\in
\mathbb B_{L(1+\gamma)}(X_R)$, we have
\[
\begin{aligned}
|x|+|y|
&\leq R+|x-Re|+|y|\\
&\leq R+\sqrt{2}L(1+\gamma)\\
&\leq (1+\sqrt{2})R.
\end{aligned}
\]
Consequently, by the growth condition on $W$,
we obtain
\begin{equation}\label{est1}
\int_{\mathbb B_{L(1+\gamma)}(X_R)}
|W|^2\,dX
\leq CR^d e^{CR}\leq e^{CR}
\end{equation}
for all sufficiently large $R$, upon possibly
enlarging $C$.

Furthermore, since
\[
h\sim R^{-1},
\qquad
\gamma=\frac{1}{4}R^{-\delta},
\]
it follows from \eqref{dv} that
\[
a_h\sim\log R,\qquad
b_\gamma \sim R^{-\delta}.
\]
In particular, recalling the definition of
$\vartheta$ in \eqref{defa}, we have
\begin{equation}\label{in1}
\vartheta^{-1}
=1+\frac{a_h}{b_\gamma}
\leq CR^\delta\log R.
\end{equation}

On the other hand, recalling that
\[
P=C(1+K^2)(h^{-d}+\gamma^{-4}),
\]
and using the estimates on the rescaled potential
established in Step 1, we obtain
\[
P\leq CR^{2+\delta}(R^d+R^{4\delta}).
\]
Thus $P$ grows at most polynomially in $R$.
Consequently, in view of \eqref{thre} and the
estimate on $a_h$, we have
\[
2P e^{2\beta_0a_h}
\leq \exp\left(CR^{1+\delta/2}\log R\right).
\]

Finally, by virtue of \eqref{incl}, we have
\[
I_e(S)\leq
\int_{\mathbb B_L(X_R)}|W|^2\,dX.
\]
Combining the preceding estimates with
\eqref{three1}, and recalling that
$S=R^{1-\delta}$, we conclude that
\begin{equation}\label{sc1}
I_e(R^{1-\delta})
\leq
\exp\left(CR^{1+\delta/2}\log R\right)
I_e(R)^\vartheta,
\end{equation}
where $\vartheta$ satisfies \eqref{in1}.
We emphasize that all the constants in the
preceding estimates are independent of the
direction $e$.

\medskip
\noindent
\emph{Step 3: The bootstrapping argument.}
We now iterate \eqref{sc1} to establish the
desired lower bound. To this end, for $R$
sufficiently large, we define
\[
R_j=R^{(1-\delta)^j},\qquad
X_j=(R_je,0),
\]
and let
\begin{equation}\label{defi}
I_j=\min\left\{1,
\int_{\mathbb B_\rho(X_j)}|W|^2\,dX\right\}.
\end{equation}
Let $m$ be the smallest positive integer such that
$R_m\leq R_*$, where $R_*>1$ is a sufficiently
large but fixed constant, chosen so that the
estimates in Steps 1 and 2 hold whenever $R_j>R_*$.
The geometry of the successive observation balls
is illustrated in Figure~\ref{fig:iteration}.

\begin{figure}[htbp]
\centering
\begin{tikzpicture}[scale=0.9,>=Latex,font=\small]

\draw[->] (-0.5,0)--(10.5,0)
node[right] {$x\cdot e$};

\foreach \x/\lab in {0/m,3/2,6/1,10/0}{
    \draw[thick] (\x,0) circle (0.25);
    \fill (\x,0) circle (1pt);
    \node[below] at (\x,-0.3) {$X_{\lab}$};
    \node[above] at (\x,0.3) {$I_{\lab}$};
}

\node at (1.5,0.2) {$\cdots$};

\draw[->] (0,1.2)--(10,1.2)
node[midway,above] {Propagation of lower bounds};

\end{tikzpicture}
\caption{The successive observation balls of fixed
radius $\rho$ in the bootstrapping argument.
}
\label{fig:iteration}
\end{figure}
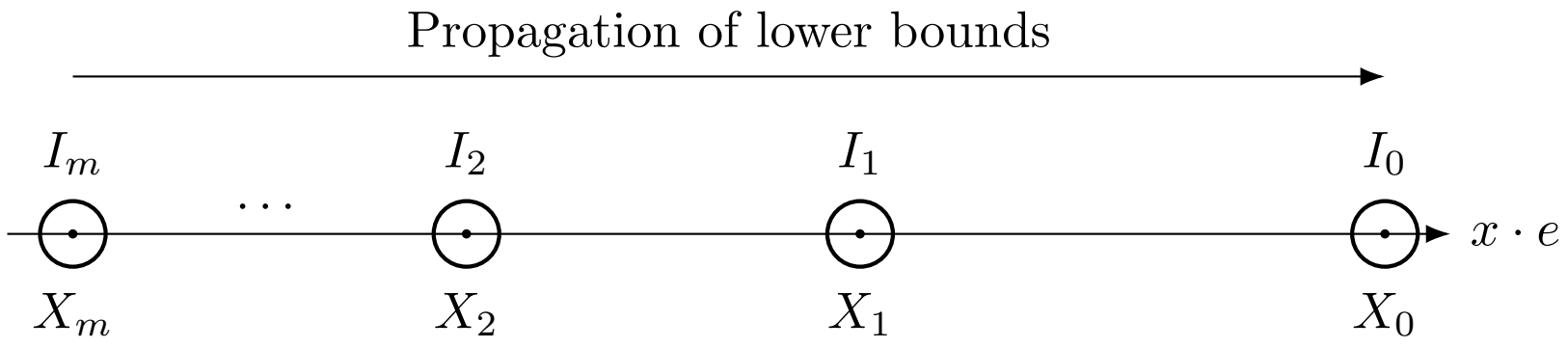

Note that this forces $R^{(1-\delta)^m}\sim 1$,
with implicit constants independent of $R$. By taking
logarithms twice, we thus obtain, for $R$ sufficiently
large,
\begin{equation}\label{bdm}
m\leq C_\delta\log\log R.
\end{equation}
Since $\delta$ is fixed throughout the iteration,
the precise value of $C_\delta$ is immaterial for
the ensuing argument.

We first absorb the logarithmic factors appearing
in \eqref{in1} and \eqref{sc1} into
suitable powers of $R$. In view of
\eqref{bdm}, we have
\[
(C\log R)^m
\leq \exp\left(C_\delta(\log\log R)^2\right)
\leq R^\delta
\]
for all sufficiently large $R$. Consequently,
since $R_j\leq R$, we obtain
\begin{equation}\label{lbd}
C\log R_j\leq C\log R\leq R^{\delta/m},
\qquad j=0,\ldots,m-1.
\end{equation}

Furthermore, by increasing $R_*$ if necessary,
we may ensure that
\[
\log R_j\leq R_j^{\delta/2}
\qquad\text{for }j=0,\ldots,m-1.
\]
Thus, applying \eqref{sc1} at scale $R_j$ and
using \eqref{in1} together with
\eqref{lbd}, we obtain
\begin{equation}\label{iter0}
I_{j+1}
\leq
\exp\left(CR_j^{1+\delta}\right)
I_j^{R_j^{-\delta}R^{-\delta/m}}.
\end{equation}
Note that the truncation at $1$ in the definition
of $I_j$ in \eqref{defi} allows us to replace the
interpolation exponent by its lower bound.
If the untruncated mass exceeds $1$, the resulting
inequality holds trivially, since $I_j=1$,
$I_{j+1}\leq1$, and the exponential prefactor
is at least $1$.

In particular, for $j=0$, \eqref{iter0}
gives
\[
I_1\leq
\exp\left(CR^{1+\delta}\right)
I_0^{R^{-\delta-\delta/m}}.
\]
Raising both sides to the power
$R^{\delta+\delta/m}$ and rearranging, we obtain
\begin{equation}\label{iter1}
I_0\geq
\exp\left(-CR^{1+2\delta+\delta/m}\right)
I_1^{R^{\delta+\delta/m}}.
\end{equation}

Similarly, applying \eqref{iter0}
with $j=1$, and recalling that
$R_1=R^{1-\delta}$, we obtain
\[
I_2\leq
\exp\left(CR^{(1-\delta)(1+\delta)}\right)
I_1^{R^{-\delta(1-\delta)-\delta/m}}.
\]
Consequently, raising both sides to the power
$R^{\delta(1-\delta)+\delta/m}$ and rearranging,
we obtain
\begin{align*}
I_1
&\geq
\exp\left(
-CR^{(1-\delta)(1+\delta)}
R^{\delta(1-\delta)+\delta/m}
\right)
I_2^{R^{\delta(1-\delta)+\delta/m}}\\
&=
\exp\left(
-CR^{(1-\delta)(1+\delta)
+\delta(1-\delta)+\delta/m}
\right)
I_2^{R^{\delta(1-\delta)+\delta/m}}.
\end{align*}
Combining the first two terms in the exponent of $R$,
we thus arrive at
\begin{equation}\label{iter21}
I_1\geq
\exp\left(
-CR^{(1-\delta)(1+2\delta)+\delta/m}
\right)
I_2^{R^{\delta(1-\delta)+\delta/m}}.
\end{equation}
Substituting \eqref{iter21} into \eqref{iter1},
we obtain
\begin{align*}
I_0\geq {}&
\exp\left(-CR^{1+2\delta+\delta/m}\right)\\
&\times
\left[
\exp\left(
-CR^{(1-\delta)(1+2\delta)+\delta/m}
\right)
I_2^{R^{\delta(1-\delta)+\delta/m}}
\right]^{R^{\delta+\delta/m}}.
\end{align*}
Distributing the outer power over the two factors
within the square brackets, we get
\begin{align*}
I_0\geq {}&
\exp\left(-CR^{1+2\delta+\delta/m}\right)\\
&\times
\exp\left(
-CR^{(1-\delta)(1+2\delta)+\delta/m}
R^{\delta+\delta/m}
\right)\times
I_2^{R^{\delta(1-\delta)+\delta/m}
R^{\delta+\delta/m}}.
\end{align*}
Combining the corresponding powers of $R$, we obtain
\begin{align*}
I_0\geq {}&
\exp\left(-CR^{1+2\delta+\delta/m}\right)\\
&\times
\exp\left(
-CR^{(1-\delta)(1+2\delta)+\delta+2\delta/m}
\right)\times
I_2^{R^{\delta+\delta(1-\delta)+2\delta/m}}.
\end{align*}
Now, noting that
\[
(1-\delta)(1+2\delta)+\delta
=1+2\delta(1-\delta)
\]
and
\[
\delta+\delta(1-\delta)
=1-(1-\delta)^2,
\]
we arrive at
\begin{align}\label{iter2}
I_0\geq {}&
\exp\left(
-CR^{1+2\delta+\delta/m}
-CR^{1+2\delta(1-\delta)+2\delta/m}
\right)\notag\\
&\times I_2^{R^{1-(1-\delta)^2+2\delta/m}}.
\end{align}
Repeating the same argument at the next scale, we have
\[
I_2\geq
\exp\left(
-CR^{(1-\delta)^2(1+2\delta)+\delta/m}
\right)
I_3^{R^{\delta(1-\delta)^2+\delta/m}}.
\]
Substituting this into the preceding estimate for $I_0$,
we obtain
\begin{align*}
I_0\geq {}&
\exp\left(
-CR^{1+2\delta+\delta/m}
-CR^{1+2\delta(1-\delta)+2\delta/m}
\right)\\
&\times
\left[
\exp\left(
-CR^{(1-\delta)^2(1+2\delta)+\delta/m}
\right)
I_3^{R^{\delta(1-\delta)^2+\delta/m}}
\right]^{R^{1-(1-\delta)^2+2\delta/m}}.
\end{align*}
Distributing the outer power over the two factors
within the square brackets and combining the
corresponding powers of $R$, we obtain
\begin{align*}
I_0\geq {}&
\exp\left(
-CR^{1+2\delta+\delta/m}
-CR^{1+2\delta(1-\delta)+2\delta/m}
\right)\\
&\times
\exp\left(
-CR^{(1-\delta)^2(1+2\delta)
+1-(1-\delta)^2+3\delta/m}
\right)\\
&\times
I_3^{R^{1-(1-\delta)^2
+\delta(1-\delta)^2+3\delta/m}}.
\end{align*}
Now, noting that
\[
(1-\delta)^2(1+2\delta)+1-(1-\delta)^2
=1+2\delta(1-\delta)^2
\]
and
\[
1-(1-\delta)^2+\delta(1-\delta)^2
=1-(1-\delta)^3,
\]
we arrive at
\begin{align*}
I_0\geq
\exp\Big(
&-CR^{1+2\delta+\delta/m}-CR^{1+2\delta(1-\delta)+2\delta/m}\\
&-CR^{1+2\delta(1-\delta)^2+3\delta/m}
\Big)
I_3^{R^{1-(1-\delta)^3+3\delta/m}}.
\end{align*}

The pattern in the successive exponents is now apparent.
More generally, since $R_j=R^{(1-\delta)^j}$,
the inequality \eqref{iter0} yields
\begin{equation}\label{iter4}
I_j\geq
\exp\left(
-CR^{(1-\delta)^j(1+2\delta)+\delta/m}
\right)
I_{j+1}^{R^{\delta(1-\delta)^j+\delta/m}}.
\end{equation}
We now keep track of the power to which $I_j$
is raised in the lower bound for $I_0$ obtained
after the first $j$ substitutions. To this end,
we note from \eqref{iter4} that, in the lower
bound for $I_i$, the quantity $I_{i+1}$ is
raised to the power
\[
R^{\delta(1-\delta)^i+\delta/m}.
\]
Since these powers multiply in the course of
successive substitutions, the power to which
$I_j$ is raised in the resulting lower bound
for $I_0$ is given by
\begin{align*}
& R^{\delta+\delta/m}
R^{\delta(1-\delta)+\delta/m}
\cdots
R^{\delta(1-\delta)^{j-1}+\delta/m}\\
&\qquad=
R^{\delta+\delta(1-\delta)+\cdots+
\delta(1-\delta)^{j-1}+j\delta/m}\\
&\qquad=
R^{1-(1-\delta)^j+j\delta/m},
\end{align*}
where in the last equality we have used the
identity
\[
\delta\sum_{i=0}^{j-1}(1-\delta)^i
=1-(1-\delta)^j.
\]

We now substitute the lower bound for $I_j$
given by \eqref{iter4} into the resulting
lower bound for $I_0$. In doing so, the
exponential factor
\[
\exp\left(
-CR^{(1-\delta)^j(1+2\delta)+\delta/m}
\right)
\]
appearing in \eqref{iter4} is raised to the
power $R^{1-(1-\delta)^j+j\delta/m}$.
Consequently, the additional exponential factor
in the lower bound for $I_0$ is
\begin{align*}
&\exp\left(
-CR^{(1-\delta)^j(1+2\delta)+\delta/m}
R^{1-(1-\delta)^j+j\delta/m}
\right)\\
&\qquad=
\exp\left(
-CR^{(1-\delta)^j(1+2\delta)
+1-(1-\delta)^j+(j+1)\delta/m}
\right)\\
&\qquad=
\exp\left(
-CR^{1+2\delta(1-\delta)^j+(j+1)\delta/m}
\right).
\end{align*}
Consequently, continuing this process up to the
$m$-th iteration, we obtain
\begin{align*}
I_0\geq
\exp\Big[-C\Big(
&R^{1+2\delta+\delta/m}+R^{1+2\delta(1-\delta)+2\delta/m}+R^{1+2\delta(1-\delta)^2+3\delta/m}\\
&+\cdots+R^{1+2\delta(1-\delta)^{m-1}+\delta}
\Big)\Big]\times
I_m^{R^{\delta+\delta(1-\delta)+\cdots+
\delta(1-\delta)^{m-1}+\delta}}.
\end{align*}
Finally again using
\[
\delta\sum_{j=0}^{m-1}(1-\delta)^j
=1-(1-\delta)^m,
\]
we can express the preceding inequality as\begin{equation}\label{iterf}
\begin{aligned}
I_0\geq
\exp\left(
-C\sum_{j=0}^{m-1}
R^{1+2\delta(1-\delta)^j+(j+1)\delta/m}
\right)
I_m^{R^{1-(1-\delta)^m+\delta}}.
\end{aligned}
\end{equation}
Here we have repeatedly used the identity
\[
\delta\sum_{i=0}^{j-1}(1-\delta)^i
=1-(1-\delta)^j.
\]

We next estimate the sum appearing in the
exponential factor on the right-hand side of
\eqref{iterf}. Since
\[
1+2\delta(1-\delta)^j
+\frac{(j+1)\delta}{m}
\leq 1+3\delta
\]
for every $j=0,\ldots,m-1$, we have
\begin{align*}
\sum_{j=0}^{m-1}
R^{1+2\delta(1-\delta)^j+(j+1)\delta/m}
&\leq mR^{1+3\delta}\\
&\leq R^{1+4\delta},
\end{align*}
where the last inequality follows from \eqref{bdm}
by choosing $R$ sufficiently large.

It remains to estimate the factor
$I_m^{R^{1-(1-\delta)^m+\delta}}$ appearing on the
right-hand side of \eqref{iterf}. To this end,
we first obtain a positive lower bound for $I_m$
which is independent of both $R$ and the direction $e$.

Recall that, by our choice of $m$,
\[
R_*^{1-\delta}<R_m\leq R_*.
\]
Consequently, the center $X_m=(R_me,0)$ of the
ball $\mathbb B_\rho(X_m)$ belongs to the fixed
compact set
\[
\mathcal K=
\left\{(x,0):
R_*^{1-\delta}\leq |x|\leq R_*\right\}.
\]
Since $W\not\equiv0$, by  unique continuation as in \cite{AKS, GL} and compactness of $\mathcal K$
we have
\[
\inf_{\tilde X\in\mathcal K}
\int_{\mathbb B_\rho(\tilde X)}|W|^2\,dX>0.
\]
Recalling the definition of $I_m$ in \eqref{defi},
we thus have
\[
I_m\geq c_0
\]
for some $c_0\in(0,1)$ independent of $R$ and $e$.
Writing $c_0=e^{-C_1}$ and noting that
\[
1-(1-\delta)^m+\delta\leq 1+\delta,
\]
we consequently obtain
\begin{align*}
I_m^{R^{1-(1-\delta)^m+\delta}}
&\geq
\exp\left(-C_1R^{1-(1-\delta)^m+\delta}\right)\\
&\geq
\exp\left(-C_1R^{1+\delta}\right).
\end{align*}
Combining the preceding estimates with
\eqref{iterf}, we conclude that
\[
I_0\geq \exp\left(-CR^{1+4\delta}\right).
\]
Recalling the definition of $I_0$, we obtain
\[
\int_{\mathbb B_\rho(Re,0)}|W|^2\,dX
\geq \exp\left(-CR^{1+4\delta}\right).
\]
Finally, since $4\delta<\eta_0$ by our choice
of $\delta$ in Step 1, it follows that
\[
\int_{\mathbb B_\rho(Re,0)}|W|^2\,dX
\geq \exp\left(-CR^{1+\eta_0}\right)
\]
for all sufficiently large $R$.
Since all the constants are independent of
the direction $e$, taking the infimum over
$e\in\mathbb S^{n-1}$ yields
\eqref{esW1}. This completes the proof.
\end{proof}

\section{Proof of Theorem \ref{main}}

\begin{proof}[Proof of Theorem \ref{main}]
Suppose that $u\not\equiv 0$. We first note that this implies  that
$u(\cdot,0)\not\equiv 0$. Indeed, if $u(\cdot,0)\equiv 0$, then
the equation and the time independence of $V$ imply successively
that $\partial_t^k u(\cdot,0)\equiv 0$ for every $k\ge 1$.
The time analyticity of $u$ which follows from the derivative estimates in \eqref{ti} would then give
$u\equiv 0$. The claim also follows from
classical backward uniqueness for parabolic equations
(see \cite{Ch,Po}).

Let $W$ be the elliptic lifting as in Lemma \ref{lift}. Thus
$W(x,0)=u(x,0)$, $W_y(x,0)=0$, and
\[
|W(x,y)|\le C e^{C(|x|+|y|)}.
\]
In particular, $W\not\equiv 0$. Fix $\eta>0$ and let
$X_0=(x_0,0)$ with $|x_0|=R$. By Proposition \ref{esW},
\[
\int_{\mathbb B_{1/2}(X_0)} |W|^2\,dX
\ge \exp\!\bigl(-C R^{1+\eta}\bigr)
\]
for all sufficiently large $R$, uniformly in $x_0$. On the other hand,
Lemma \ref{bbd} gives, for some fixed $\theta\in(0,1)$,
\[
\int_{\mathbb B_{1/2}(X_0)} |W|^2\,dX
\le C
\left(\int_{B_1(x_0)} |u(x,0)|^2\,dx\right)^\theta
\left(\int_{\mathbb B_2(X_0)} |W|^2\,dX\right)^{1-\theta}.
\]
The growth bound for $W$ gives
$\int_{B_2(X_0)} |W|^2\,dX\le C e^{CR}$.
Combining these estimates and enlarging $C$, we obtain
\begin{equation}\label{lower}
\int_{B_1(x_0)} |u(x,0)|^2\,dx
\ge \exp\!\bigl(-C R^{1+\eta}\bigr),
\end{equation}
uniformly for $|x_0|=R$ and all sufficiently large $R$.

Finally, suppose that
\[
K:=\int_{\mathbb R^n} e^{|x|^{1+\varepsilon}}
     |u(x,0)|^2\,dx<\infty
\]
for some $\varepsilon>0$. Since $|x|\ge R-1$ on $B_1(x_0)$
when $|x_0|=R$, we have
\[
\int_{B_1(x_0)} |u(x,0)|^2\,dx
\le K\exp\!\bigl(-(R-1)^{1+\varepsilon}\bigr).
\]
This contradicts the lower bound in \eqref{lower} with $\eta=\varepsilon/2$ as
$R\to\infty$. Hence $u\equiv 0$.
\end{proof}

%\bibitem{ARRV} G. Alessandrini, L. Rondi, E. Rosset and S. Vessella, \emph{The stability for the Cauchy problem for elliptic equations}, Inverse Problems 25 (2009), 123004; arXiv:0907.2882, Theorem 1.10.

\end{document}